\documentclass[12pt,a4paper]{article}
\usepackage{latexsym,amssymb,amsfonts,amsmath,amsthm,nccmath,float,graphicx,multirow,enumitem,setspace,bm,authblk,tabularx,longtable,mathrsfs,needspace}
\usepackage{booktabs}
\usepackage[dvipsnames]{xcolor}
\usepackage[hidelinks,hyperfootnotes=false]{hyperref}
\usepackage[margin=1.83cm]{geometry}
\usepackage{placeins}
\hypersetup{
	colorlinks,
	linkcolor={red!80!black},
	citecolor={blue!80!black},
	urlcolor={blue!80!black}
}

\newtheorem{theorem}{Theorem}[section]
\newtheorem{lemma}{Lemma}[section]

\newtheorem{Open Problem}{Open Problem}[section]

\newcommand{\Z}{\mathbb Z}
\newcommand{\F}{\mathbb F}

\newcommand{\doi}[1]{\href{https://doi.org/#1}{\nolinkurl{doi:#1}}}

\allowdisplaybreaks

\begin{document}

\title{Existence of skew starters in cyclic groups}

\author[a]{Zehui Huang}
\author[a]{Xiaomiao Wang}
\author[b,c]{Tao Feng}
\author[b]{Hengrui Liu}
\affil[a]{School of Mathematics and Statistics, Ningbo University, Ningbo, 315211, P.R. China}
\affil[b]{School of Mathematics and Statistics, Beijing Jiaotong University, Beijing, 100044, P.R. China}
\affil[c]{Hebei Provincial Key Laboratory of Mathematical Theory and Analysis for Network and Data Science, Beijing Jiaotong University, Beijing, 100044, P.R. China}

\renewcommand*{\Affilfont}{\small\it}
\renewcommand\Authands{ and }

\affil[ ]{zehuihmath@163.com; wangxiaomiao@nbu.edu.cn; tfeng@bjtu.edu.cn; henryleo@bjtu.edu.cn}
\date{}
\maketitle

\begin{abstract}
Let $\Z_v$ denote the additive group of integers modulo $v$ with identity $0$. A skew starter in $\Z_v$
is a set of unordered pairs $\{\{x_i,y_i\}:1\le i\le (v-1)/2\bigr\}$
such that these pairs partition $\Z_v\setminus\{0\}$, and both the set $\{\pm(x_i-y_i):1\le i\le (v-1)/2\}$ and the set $\{\pm(x_i+y_i):1\le i\le (v-1)/2\}$ equal $\Z_v\setminus\{0\}$. We resolve the existence problem posed by Dinitz and Stinson (1992) by proving that, for $v\ge3$, a skew starter exists in $\Z_v$ if and only if $v>5$ and $\gcd(v,6)=1$. We apply this result to the construction of cyclic skew Room squares and Hamilton path tournament designs.
\end{abstract}

\noindent {\bf Keywords}: skew starter; cyclic skew Room square; Hamilton path tournament design

\section{Introduction}
Let $\Z_v$ denote the additive group of integers modulo $v$ with identity $0$. A \emph{starter} in $\Z_v$ is a set $\mathcal{S}=\{\{x_i,y_i\}:1\le i\le (v-1)/2\}$ of unordered pairs satisfying the following conditions.
\begin{enumerate}[label=\textup{(\arabic*)}]
\item [$(1)$] $\{x_i:1\le i\le (v-1)/2\}\cup\{y_i:1\le i\le (v-1)/2\}=\Z_v\setminus\{0\}$;
\item [$(2)$] $\{\pm(x_i-y_i):1\le i\le (v-1)/2\}=\Z_v\setminus\{0\}$.
\end{enumerate}
A starter is \emph{skew} if it also satisfies the following condition.
\begin{enumerate}
\item [$(3)$] $\{\pm(x_i+y_i):1\le i\le (v-1)/2\}=\Z_v\setminus\{0\}$.
\end{enumerate}

Skew starters have applications to Room squares and related designs~\cite{A,con,ds,sm,sw}, partitioned balanced tournament designs~\cite{lv}, nested cycle systems~\cite{lrs}, Hamilton path tournament designs~\cite{H}, and cyclic balanced sampling plans excluding contiguous units~\cite{gwf}. They also arise in the construction of optical orthogonal codes~\cite{cgz}, quaternary constant weight codes~\cite{wf,zg}, and optical orthogonal signature pattern codes~\cite{pc}. Wallis and Mullin~\cite{wm} established the following necessary condition in 1973.

\begin{lemma}[\cite{wm}]\label{lem:necessary}
A skew starter in $\Z_v$ exists only if $\gcd(v,6)=1$.
\end{lemma}

Dinitz and Stinson~\cite{ds} posed the following open problem in 1992.

\begin{Open Problem}\label{open}
Prove that there exists a skew starter in $\Z_v$ for all $v$ such that $\gcd(v,6)=1$.
\end{Open Problem}

Two known families yield skew starters in cyclic groups of prime order. The first, introduced by Mullin and Nemeth~\cite{mn} in 1969, gives a skew starter in $\F_q\setminus\{0\}$ whenever $q=2^kt+1$ is a prime power with $k\ge1$ and odd $t>1$. The second, commonly called the Chong--Chan--Dinitz family, gives a skew starter in $\Z_v$ whenever $v=16t^2+1$. Lins and Schellenberg~\cite{ls} gave a simpler presentation of this construction. Together, these constructions yield Lemma~\ref{lem:prime}. See, for example, \cite[Lemma 2.1]{Liaw} and \cite[Corollary 1.4]{st}.

\begin{lemma}[\cite{Liaw},\cite{st}]\label{lem:prime}
If $v>5$ is prime, then there exists a skew starter in $\Z_v$.
\end{lemma}

Chen, Ge and Zhu~\cite{cgz} gave the following product construction.

\begin{lemma}[{\cite[Lemma 2.3]{cgz}}]\label{lem:product}
If there exist skew starters in $\Z_m$ and $\Z_n$, then there exists a skew starter in $\Z_{mn}$.
\end{lemma}

Lemmas~\ref{lem:prime} and \ref{lem:product} imply that a skew starter exists in $\Z_v$ whenever $\gcd(v,30)=1$ (see Stinson~\cite[Lemma 1.6]{st}). The most general previous existence result is due to Chen, Ge and Zhu~\cite{cgz} and gives a partial answer to the open problem.

\begin{lemma}[{\cite[Theorem 1.2]{cgz}}]\label{lem:cgz}
A skew starter exists in $\Z_v$ for every integer $v>1$ such that $\gcd(v,150)=1$ or $25$.
\end{lemma}

We settle Open Problem \ref{open} by determining exactly which cyclic groups of order at least three admit a skew starter.

\begin{theorem}\label{thm:main}
Let $v\ge3$ be an integer. A skew starter exists in $\Z_v$ if and only if
$v\ge7$ and $\gcd(v,6)=1$.
\end{theorem}

Section~\ref{sec-cyclic} proves Theorem~\ref{thm:main} on the existence of skew starters in cyclic groups. Section~\ref{sec-applications} applies this result to cyclic skew Room squares and Hamilton path tournament designs.

\section{Skew starters in cyclic groups}\label{sec-cyclic}

For an unordered pair $\{x,y\}$, a \emph{difference representative} is either $x-y$ or $y-x$. We order the elements of $\Z_v$ by their least nonnegative integer representatives $0,1,\ldots,v-1$. Write $\Z_v^*=\Z_v\setminus\{0\}$. For any set $X$, let $\pm X=X\cup(-X)$, and write $-(u,v)=(-u,-v)$.

\begin{lemma}\label{lem:eis}
For every prime $p\ge19$ with $p\equiv1\pmod6$, there exists a skew starter in $\Z_p\times\Z_5$.
\end{lemma}

\begin{proof}

Choose $\alpha\in\Z_p^*$ of order $6$. Then $\alpha^3=-1$,
$\alpha^2=\alpha-1$, and
$H=\langle\alpha\rangle=\{\pm1,\pm\alpha,\pm(\alpha-1)\}$.
The cosets $H$, $(1+\alpha)H$, and $2H$ are distinct. To see this, note that $H$ consists of the sixth roots of unity and that
$$1^6=1,\qquad (1+\alpha)^6=(3\alpha)^3=-27,\qquad 2^6=64.$$
The pairwise differences of these sixth powers have absolute values $28$, $63$, and $91$, none of which is divisible by $p\ge19$. We may therefore choose a set $B$ of coset representatives for $H$ in $\Z_p^*$ with $\{1,1+\alpha,2\}\subseteq B$.

Let
$$ \mathcal A=\bigcup_{b\in B\setminus\{1,\alpha+1,2\}}\{
   \{(b\alpha^{2j},\, c),(b\alpha^{2j+1},\, 2c)\}:
   0\le j\le2,\ c\in\Z_5\}.$$
Let $\mathcal B$ be the family of $47$ pairs in Table~\ref{tab:47}. We show that $\mathcal A\cup\mathcal B$ is a skew starter in $\Z_p\times\Z_5$.

Set $F=H\cup(1+\alpha)H\cup2H$. Since $\alpha^2=\alpha-1\in H$, we have
\begin{align*}
 F=(\alpha-1)F=&\pm\{1,\alpha,\alpha-1,1+\alpha,2\alpha-1,\alpha-2,
             2,2\alpha,2\alpha-2\},\\
 (1+\alpha)F=&\pm\{1+\alpha,2\alpha-1,\alpha-2,3\alpha,
              3\alpha-3,3,2\alpha+2,4\alpha-2,2\alpha-4\}.
\end{align*}
We first verify that the pairs in $\mathcal A\cup\mathcal B$ partition $(\Z_p\times\Z_5)\setminus\{(0,0)\}$. The elements occurring in the pairs in $\mathcal A$ are
$$\{(x,\,c):x\in \bigcup_{b\in B\setminus\{1,1+\alpha,2\}}bH,\ c\in\Z_5\}=(\Z_p^*\setminus F)\times \Z_5.$$
The $47$ pairs in $\mathcal B$ cover $((F\cup\{0\})\times \Z_5)\setminus\{(0,0)\}$. Thus the pairs in $\mathcal A\cup\mathcal B$ partition the required set.

The differences of the pairs in $\mathcal A$ are $\pm((\alpha-1)b\alpha^{2j}, c)$, where $b\in B\setminus\{1,\alpha+1,2\}$, $0\le j\le2$, and $c\in\Z_5$. As $j$ ranges from $0$ to $2$, the values $\pm\alpha^{2j}$ run through $H$. Thus the differences form the set
$$\left(\bigcup_{b\in B\setminus\{1,\alpha+1,2\}}(\alpha-1)bH\right)\times \Z_5=(\Z_p^*\setminus (\alpha-1)F)\times \Z_5.$$
Table~\ref{tab:47} shows that the differences of the pairs in $\mathcal B$ are precisely the elements of $(((\alpha-1)F\cup\{0\})\times \Z_5)\setminus\{(0,0)\}$. Thus the differences of the pairs in $\mathcal A\cup\mathcal B$ comprise every element of $(\Z_p\times\Z_5)\setminus\{(0,0)\}$ exactly once.

To verify the skew condition, observe that the sums of the pairs in $\mathcal A$ are of the form $((\alpha+1)b\alpha^{2j}, 3c)$, where $b\in B\setminus\{1,\alpha+1,2\}$, $0\le j\le2$ and $c\in\Z_5$. These sums and their negatives give
\begin{align*}
&\{\pm((\alpha+1)b\alpha^{2j}, 3c),\ b\in B\setminus\{1,\alpha+1,2\},\ 0\le j\le2,\ c\in\Z_5\}\\
=&\left(\bigcup_{b\in B\setminus\{1,\alpha+1,2\}}(\alpha+1)bH\right)\times \Z_5=(\Z_p^*\setminus (\alpha+1)F)\times \Z_5.
\end{align*}
By Table~\ref{tab:47}, the sums of the pairs in $\mathcal B$ and their negatives are precisely the elements of $(((\alpha+1)F\cup\{0\})\times \Z_5)\setminus\{(0,0)\}$. Thus the sums of the pairs in $\mathcal A\cup\mathcal B$ and their negatives comprise every element of $(\Z_p\times\Z_5)\setminus\{(0,0)\}$ exactly once.

\setlength{\LTcapwidth}{\textwidth}
{\footnotesize \begin{longtable}{lcc|lcc}
\hline
\raisebox{.5em}{Pair} & \shortstack{Difference\\\makebox[0pt]{Representative}} & \raisebox{.5em}{Sum}&
\raisebox{.5em}{Pair} & \shortstack{Difference\\\makebox[0pt]{Representative}} & \raisebox{.5em}{Sum}\\
\hline
$\{(1,0), (1-\alpha,0)\}$ & $(\alpha,0)$ & $(2-\alpha,0)$ &
$\{(1,1), (2,4)\}$ & $(-1,\,2)$ & $(3,0)$ \\
$\{(1,2), (\alpha,4)\}$ & $(\alpha-1,2)$ & $(1+\alpha,1)$ &
$\{(1,3), (\alpha,2)\}$ & $(1-\alpha,1)$ & $(1+\alpha,0)$ \\
$\{(1,4), (-1,3)\}$ & $(2,1)$ & $(0,2)$ &
$\{(\alpha,0), (\alpha-1,4)\}$ & $(1,1)$ & $(2\alpha-1,4)$ \\
$\{(\alpha,1), (2\alpha,3)\}$ & $(\alpha,2)$ & $(3\alpha,4)$ &
$\{(\alpha,3), (2\alpha,4)\}$ & $(\alpha,1)$ & $(3\alpha,2)$ \\
$\{(\alpha-1,0), (1-\alpha,1)\}$ & $(2-2\alpha,1)$ & $(0,1)$ &
$\{(\alpha-1,1), (-1,2)\}$ & $(-\alpha,1)$ & $(\alpha-2,3)$ \\
$\{(\alpha-1,2), (-1,4)\}$ & $(-\alpha,2)$ & $(\alpha-2,1)$ &
$\{(\alpha-1,3), (2\alpha-2,3)\}$ & $(\alpha-1,0)$ & $(3\alpha-3,1)$ \\
$\{(-1,0), (-\alpha,2)\}$ & $(1-\alpha,2)$ & $(-1-\alpha,2)$ &
$\{(-1,1), (-\alpha,0)\}$ & $(\alpha-1,1)$ & $(-1-\alpha,1)$ \\
$\{(-\alpha,1), (1-\alpha,3)\}$ & $(1,2)$ & $(1-2\alpha,4)$ &
$\{(-\alpha,3), (1-\alpha,2)\}$ & $(-1,1)$ & $(1-2\alpha,0)$ \\
$\{(-\alpha,4), (1-\alpha,4)\}$ & $(1,0)$ & $(1-2\alpha,3)$ &
$\{(1+\alpha,0), (2-\alpha,4)\}$ & $(2\alpha-1,1)$ & $(3,4)$ \\
$\{(1+\alpha,1), (2-\alpha,1)\}$ & $(2\alpha-1,0)$ & $(3,2)$ &
$\{(1+\alpha,2), (2\alpha-1,3)\}$ & $(\alpha-2,1)$ & $(3\alpha,0)$ \\
$\{(1+\alpha,3), (0,4)\}$ & $(-1-\alpha,1)$ & $(1+\alpha,2)$ &
$\{(1+\alpha,4), (2\alpha-1,4)\}$ & $(\alpha-2,0)$ & $(3\alpha,3)$ \\
$\{(2\alpha-1,0), (2\alpha-1,2)\}$ & $(0,2)$ & $(4\alpha-2,2)$ &
$\{(2\alpha-1,1), (\alpha-2,4)\}$ & $(1+\alpha,2)$ & $(3\alpha-3,0)$ \\
$\{(\alpha-2,0), (0,2)\}$ & $(2-\alpha,2)$ & $(\alpha-2,2)$ &
$\{(\alpha-2,1), (-1-\alpha,3)\}$ & $(1-2\alpha,2)$ & $(-3,4)$ \\
$\{(\alpha-2,2), (-1-\alpha,0)\}$ & $(2\alpha-1,2)$ & $(-3,2)$ &
$\{(\alpha-2,3), (0,1)\}$ & $(\alpha-2,2)$ & $(\alpha-2,4)$ \\
$\{(-1-\alpha,1), (-1-\alpha,2)\}$ & $(0,1)$ & $(-2-2\alpha,3)$ &
$\{(-1-\alpha,4), (1-2\alpha,0)\}$ & $(2-\alpha,1)$ & $(-3\alpha,4)$ \\
$\{(1-2\alpha,1), (2-\alpha,2)\}$ & $(1+\alpha,1)$ & $(3-3\alpha,3)$ &
$\{(1-2\alpha,2), (2-\alpha,0)\}$ & $(-1-\alpha,2)$ & $(3-3\alpha,2)$ \\
$\{(1-2\alpha,3), (2-\alpha,3)\}$ & $(1+\alpha,0)$ & $(3-3\alpha,1)$ &
$\{(1-2\alpha,4), (0,3)\}$ & $(1-2\alpha,1)$ & $(1-2\alpha,2)$ \\
$\{(2,0), (2-2\alpha,1)\}$ & $(-2\alpha,1)$ & $(4-2\alpha,1)$ &
$\{(2,1), (2-2\alpha,3)\}$ & $(-2\alpha,2)$ & $(4-2\alpha,4)$ \\
$\{(2,2), (2-2\alpha,0)\}$ & $(2\alpha,2)$ & $(4-2\alpha,2)$ &
$\{(2,3), (2-2\alpha,2)\}$ & $(2\alpha,1)$ & $(4-2\alpha,0)$ \\
$\{(2\alpha,0), (2\alpha-2,0)\}$ & $(2,0)$ & $(4\alpha-2,0)$ &
$\{(2\alpha,1), (2\alpha-2,2)\}$ & $(-2,1)$ & $(4\alpha-2,3)$ \\
$\{(2\alpha,2), (2\alpha-2,4)\}$ & $(-2,2)$ & $(4\alpha-2,1)$ &
$\{(2\alpha-2,1), (-2,1)\}$ & $(2\alpha,0)$ & $(2\alpha-4,2)$ \\
$\{(-2,0), (-2\alpha,0)\}$ & $(2\alpha-2,0)$ & $(-2-2\alpha,0)$ &
$\{(-2,2), (-2\alpha,4)\}$ & $(2-2\alpha,2)$ & $(-2-2\alpha,1)$ \\
$\{(-2,3), (-2\alpha,1)\}$ & $(2\alpha-2,2)$ & $(-2-2\alpha,4)$ &
$\{(-2,4), (-2\alpha,3)\}$ & $(2\alpha-2,1)$ & $(-2-2\alpha,2)$ \\
$\{(-2\alpha,2), (2-2\alpha,4)\}$ & $(2,2)$ & $(2-4\alpha,1)$ &&&\\
\hline\noalign{\vskip 8pt}
\caption{{\small Pairs in $\mathcal B$ in Lemma~\ref{lem:eis}, with their difference representatives and sums.}}
\label{tab:47}
\end{longtable}}
\end{proof}

The following lemma, whose proof is straightforward and therefore omitted, will be used in the proofs of Lemmas~\ref{lem:char} and~\ref{lem:gauss}.

\begin{lemma}\label{lem:lift}
For $x,y\in\Z_p$, define a family on $\Z_p\times \Z_5$ by
$$\mathcal{L}(x,y)=\{\{(x,0),(y,0)\}, \{(x,1),(-y,3)\}, \{(-x,3),(y,4)\}, \{(-x,2),(y,1)\}, \{(x,4),(-y,2)\}\}.$$
Then the following identities hold:
$$\begin{aligned}
\bigcup_{\{u,v\}\in \mathcal{L}(x,y)}\{u,v\}
   &=(\{x,y\}\times\{0,1,4\})\cup(\{-x,-y\}\times\{2,3\}),\\
 \{\pm(u-v):\{u,v\}\in \mathcal{L}(x,y)\}
   &=(\{\pm(x-y)\}\times\{0\})\cup(\{\pm(x+y)\}\times \Z_5^*),\\
 \{\pm(u+v):\{u,v\}\in \mathcal{L}(x,y)\}
   &=(\{\pm(x+y)\}\times\{0\})\cup(\{\pm(x-y)\}\times \Z_5^*).
\end{aligned}$$
\end{lemma}

\begin{lemma}\label{lem:char}
For every prime $p\ge47$ with $p\equiv11\pmod{12}$, there exists a skew starter in $\Z_{p}\times \Z_5$.
\end{lemma}
\begin{proof}

Let $\chi$ denote the quadratic character of $\Z_p$, and let $Q$ be the set of nonzero squares. Since $p\equiv11\pmod{12}$, we have $\chi(-1)=-1$ and $\chi(3)=1$. Set $a=-2\chi(2)$. Then $\chi(a)=-1$ and $a\ne\pm1$. Define $X$ by
\begin{align*}
 X&=\{j\chi(j):j\in\{1,2,3,4,5,6,8,9,10,12\}\}\\
  &=\{1,2\chi(2),3,4,5\chi(5),6\chi(2),8\chi(2),9,10\chi(2)\chi(5),12\}.
\end{align*}
Since $\chi(-1)=-1$, each $j\chi(j)$ is a square. The ten integers in $X$ are distinct modulo $p$ because $p>24$.
Let
$$\mathcal A=\bigcup_{x\in Q\setminus X}\mathcal{L}(x,ax).$$
Let $\mathcal B$ be the family of $52$ pairs in the case of Table~\ref{tab:11} specified by $\chi(2)$ and $\chi(5)$. We show that $\mathcal A\cup\mathcal B$ is a skew starter in $\Z_p\times\Z_5$.

We first verify that the pairs in $\mathcal A\cup\mathcal B$ partition $(\Z_p\times\Z_5)\setminus\{(0,0)\}$. Since $aQ=-Q=\Z_p^*\setminus Q$, the pairs $\{x,ax\}$ with $x\in Q$ partition $\Z_p^*$. By Lemma \ref{lem:lift} the elements occurring in the pairs of $\mathcal A$ are

\begin{align*}
&\bigcup_{x\in Q\setminus X}(\{x,ax\}\times \{0,1,4\})\cup(\{-x,-ax\}\times \{2,3\})\\
=&(\Z_p^*\times \Z_5)\setminus (((X\cup aX)\times \{0,1,4\})\cup((-X\cup -aX)\times \{2,3\})).
\end{align*}
The $52$ pairs in $\mathcal B$ cover $((X\cup aX)\times \{0,1,4\})\cup((-X\cup -aX)\times \{2,3\})\cup(\{0\}\times \Z_5^*)$. Thus the pairs in $\mathcal A\cup\mathcal B$ partition the required set.

For the difference condition, note that $(1-a)(\pm Q)=(1+a)(\pm Q)=\Z_p^*$. By Lemma \ref{lem:lift} the differences of the pairs in $\mathcal A$ are the elements of
\begin{align*}
&\bigcup_{x\in Q\setminus X}(\{\pm(1-a)x\}\times \{0\})\cup(\{\pm(1+a)x\}\times \Z_5^*)\\
=&(\Z_p^*\times \Z_5)\setminus ((\pm(1-a)X\times \{0\})\cup(\pm(1+a)X\times \Z_5^*)).
\end{align*}
By Table \ref{tab:11}, the differences of the pairs in $\mathcal B$ are precisely the elements of $(\pm(1-a)X\times \{0\})\cup(\pm(1+a)X\times \Z_5^*)\cup(\{0\}\times \Z_5^*)$. Thus the differences of the pairs in $\mathcal A\cup\mathcal B$ comprise every element of $(\Z_p\times\Z_5)\setminus\{(0,0)\}$ exactly once.

For the skew condition, Lemma~\ref{lem:lift} shows that the sums of the pairs in $\mathcal A$ and their negatives form the set
\begin{align*}
&\bigcup_{x\in Q\setminus X}(\{\pm(1+a)x\}\times \{0\})\cup(\{\pm(1-a)x\}\times \Z_5^*)\\
=&(\Z_p^*\times \Z_5)\setminus ((\pm(1+a)X\times \{0\})\cup(\pm(1-a)X\times \Z_5^*)).
\end{align*}
By Table \ref{tab:11}, the sums of the pairs in $\mathcal B$ and their negatives are precisely the elements of $(\pm(1+a)X\times \{0\})\cup(\pm(1-a)X\times \Z_5^*)\cup(\{0\}\times \Z_5^*)$. Thus the sums of the pairs in $\mathcal A\cup\mathcal B$ and their negatives comprise every element of $(\Z_p\times\Z_5)\setminus\{(0,0)\}$ exactly once.

\setlength{\LTcapwidth}{\textwidth}
{\setstretch{1}\footnotesize
\renewcommand{\arraystretch}{0.94}
\setlength{\tabcolsep}{10pt}
\begin{longtable}{lcc|lcc}
\hline
\raisebox{.5em}{Pair} & \shortstack{Difference\\\makebox[0pt]{Representative}} & \raisebox{.5em}{Sum} &
\raisebox{.5em}{Pair} & \shortstack{Difference\\\makebox[0pt]{Representative}} & \raisebox{.5em}{Sum}\\
\hline
\endfirsthead
\endhead
\multicolumn{6}{l}{$ (\chi(2),\chi(5))=(-1,-1) $}\\*
\cline{1-6}\noalign{\nobreak\vskip\arrayrulewidth\nobreak}
$\{(-24,2),(12,0)\}$ & $(-36,2)$ & $(-12,2)$ &
$\{(-24,3),(-6,2)\}$ & $(-18,1)$ & $(-30,0)$ \\
$\{(-20,2),(10,1)\}$ & $(-30,1)$ & $(-10,3)$ &
$\{(-20,3),(10,4)\}$ & $(30,1)$ & $(-10,2)$ \\
$\{(-18,2),(9,4)\}$ & $(27,2)$ & $(-9,1)$ &
$\{(-18,3),(9,1)\}$ & $(-27,2)$ & $(-9,4)$ \\
$\{(-16,0),(-8,0)\}$ & $(-8,0)$ & $(-24,0)$ &
$\{(-16,1),(20,0)\}$ & $(-36,1)$ & $(4,1)$ \\
$\{(-16,4),(8,3)\}$ & $(-24,1)$ & $(-8,2)$ &
$\{(-12,0),(12,1)\}$ & $(24,1)$ & $(0,1)$ \\
$\{(-12,1),(6,4)\}$ & $(-18,2)$ & $(-6,0)$ &
$\{(-12,2),(24,4)\}$ & $(36,2)$ & $(12,1)$ \\
$\{(-12,3),(-3,2)\}$ & $(-9,1)$ & $(-15,0)$ &
$\{(-12,4),(24,0)\}$ & $(36,1)$ & $(12,4)$ \\
$\{(-10,0),(8,2)\}$ & $(18,2)$ & $(-2,2)$ &
$\{(-10,1),(5,3)\}$ & $(15,2)$ & $(-5,4)$ \\
$\{(-10,2),(20,4)\}$ & $(30,2)$ & $(10,1)$ &
$\{(-10,3),(20,1)\}$ & $(-30,2)$ & $(10,4)$ \\
$\{(-10,4),(5,2)\}$ & $(-15,2)$ & $(-5,1)$ &
$\{(-9,2),(18,1)\}$ & $(-27,1)$ & $(9,3)$ \\
$\{(-9,3),(18,4)\}$ & $(27,1)$ & $(9,2)$ &
$\{(-8,1),(16,3)\}$ & $(24,2)$ & $(8,4)$ \\
$\{(-8,2),(2,2)\}$ & $(-10,0)$ & $(-6,4)$ &
$\{(-8,3),(4,4)\}$ & $(12,1)$ & $(-4,2)$ \\
$\{(-8,4),(16,2)\}$ & $(-24,2)$ & $(8,1)$ &
$\{(-6,0),(-6,3)\}$ & $(0,2)$ & $(-12,3)$ \\
$\{(-6,1),(12,2)\}$ & $(18,1)$ & $(6,3)$ &
$\{(-6,4),(3,0)\}$ & $(9,1)$ & $(-3,4)$ \\
$\{(-5,0),(4,3)\}$ & $(-9,2)$ & $(-1,3)$ &
$\{(-5,1),(10,2)\}$ & $(15,1)$ & $(5,3)$ \\
$\{(-5,4),(10,3)\}$ & $(-15,1)$ & $(5,2)$ &
$\{(-4,0),(8,4)\}$ & $(-12,1)$ & $(4,4)$ \\
$\{(-4,1),(8,1)\}$ & $(-12,0)$ & $(4,2)$ &
$\{(-4,2),(2,4)\}$ & $(6,2)$ & $(-2,1)$ \\
$\{(-4,3),(-2,3)\}$ & $(-2,0)$ & $(-6,1)$ &
$\{(-4,4),(1,4)\}$ & $(-5,0)$ & $(-3,3)$ \\
$\{(-3,3),(6,0)\}$ & $(9,2)$ & $(3,3)$ &
$\{(-2,0),(1,1)\}$ & $(3,1)$ & $(-1,1)$ \\
$\{(-2,1),(4,1)\}$ & $(-6,0)$ & $(2,2)$ &
$\{(-2,2),(10,0)\}$ & $(-12,2)$ & $(8,2)$ \\
$\{(-2,4),(4,2)\}$ & $(-6,2)$ & $(2,1)$ &
$\{(-1,2),(2,1)\}$ & $(-3,1)$ & $(1,3)$ \\
$\{(-1,3),(2,3)\}$ & $(-3,0)$ & $(1,1)$ &
$\{(0,1),(0,2)\}$ & $(0,1)$ & $(0,3)$ \\
$\{(0,3),(3,1)\}$ & $(-3,2)$ & $(3,4)$ &
$\{(0,4),(6,3)\}$ & $(-6,1)$ & $(6,2)$ \\
$\{(1,0),(2,0)\}$ & $(-1,0)$ & $(3,0)$ &
$\{(3,4),(6,1)\}$ & $(3,2)$ & $(9,0)$ \\
$\{(4,0),(8,0)\}$ & $(-4,0)$ & $(12,0)$ &
$\{(6,2),(12,3)\}$ & $(6,1)$ & $(18,0)$ \\
$\{(9,0),(18,0)\}$ & $(-9,0)$ & $(27,0)$ &
$\{(12,4),(24,1)\}$ & $(12,2)$ & $(36,0)$ \\
\hline
\multicolumn{6}{l}{$ (\chi(2),\chi(5))=(-1,1) $}\\*
\cline{1-6}\noalign{\nobreak\vskip\arrayrulewidth\nobreak}
$\{(-24,2),(6,3)\}$ & $(30,1)$ & $(-18,0)$ &
$\{(-24,3),(12,1)\}$ & $(-36,2)$ & $(-12,4)$ \\
$\{(-20,0),(-16,0)\}$ & $(-4,0)$ & $(-36,0)$ &
$\{(-20,1),(16,2)\}$ & $(36,1)$ & $(-4,3)$ \\
$\{(-20,4),(10,3)\}$ & $(-30,1)$ & $(-10,2)$ &
$\{(-18,2),(9,4)\}$ & $(27,2)$ & $(-9,1)$ \\
$\{(-18,3),(9,1)\}$ & $(-27,2)$ & $(-9,4)$ &
$\{(-16,1),(8,3)\}$ & $(24,2)$ & $(-8,4)$ \\
$\{(-16,4),(8,2)\}$ & $(-24,2)$ & $(-8,1)$ &
$\{(-12,0),(24,4)\}$ & $(-36,1)$ & $(12,4)$ \\
$\{(-12,1),(3,4)\}$ & $(-15,2)$ & $(-9,0)$ &
$\{(-12,2),(6,1)\}$ & $(-18,1)$ & $(-6,3)$ \\
$\{(-12,3),(24,0)\}$ & $(36,2)$ & $(12,3)$ &
$\{(-12,4),(12,0)\}$ & $(24,1)$ & $(0,4)$ \\
$\{(-10,0),(2,2)\}$ & $(12,2)$ & $(-8,2)$ &
$\{(-10,1),(20,3)\}$ & $(30,2)$ & $(10,4)$ \\
$\{(-10,2),(5,1)\}$ & $(-15,1)$ & $(-5,3)$ &
$\{(-10,3),(5,4)\}$ & $(15,1)$ & $(-5,2)$ \\
$\{(-10,4),(20,2)\}$ & $(-30,2)$ & $(10,1)$ &
$\{(-9,2),(18,1)\}$ & $(-27,1)$ & $(9,3)$ \\
$\{(-9,3),(18,4)\}$ & $(27,1)$ & $(9,2)$ &
$\{(-8,0),(4,1)\}$ & $(12,1)$ & $(-4,1)$ \\
$\{(-8,1),(10,2)\}$ & $(18,1)$ & $(2,3)$ &
$\{(-8,2),(4,2)\}$ & $(-12,0)$ & $(-4,4)$ \\
$\{(-8,3),(10,1)\}$ & $(-18,2)$ & $(2,4)$ &
$\{(-8,4),(16,3)\}$ & $(-24,1)$ & $(8,2)$ \\
$\{(-6,0),(-6,3)\}$ & $(0,2)$ & $(-12,3)$ &
$\{(-6,1),(0,3)\}$ & $(6,2)$ & $(-6,4)$ \\
$\{(-6,2),(6,0)\}$ & $(-12,2)$ & $(0,2)$ &
$\{(-6,4),(3,0)\}$ & $(9,1)$ & $(-3,4)$ \\
$\{(-5,2),(10,4)\}$ & $(15,2)$ & $(5,1)$ &
$\{(-5,3),(4,0)\}$ & $(9,2)$ & $(-1,3)$ \\
$\{(-4,0),(1,0)\}$ & $(-5,0)$ & $(-3,0)$ &
$\{(-4,1),(5,0)\}$ & $(-9,1)$ & $(1,1)$ \\
$\{(-4,2),(8,1)\}$ & $(-12,1)$ & $(4,3)$ &
$\{(-4,3),(2,1)\}$ & $(-6,2)$ & $(-2,4)$ \\
$\{(-4,4),(-1,2)\}$ & $(-3,2)$ & $(-5,1)$ &
$\{(-3,2),(0,1)\}$ & $(-3,1)$ & $(-3,3)$ \\
$\{(-3,3),(0,4)\}$ & $(3,1)$ & $(-3,2)$ &
$\{(-2,0),(8,0)\}$ & $(-10,0)$ & $(6,0)$ \\
$\{(-2,1),(1,1)\}$ & $(-3,0)$ & $(-1,2)$ &
$\{(-2,2),(1,4)\}$ & $(3,2)$ & $(-1,1)$ \\
$\{(-2,3),(-1,3)\}$ & $(-1,0)$ & $(-3,1)$ &
$\{(-2,4),(4,3)\}$ & $(-6,1)$ & $(2,2)$ \\
$\{(0,2),(6,2)\}$ & $(-6,0)$ & $(6,4)$ &
$\{(2,0),(10,0)\}$ & $(-8,0)$ & $(12,0)$ \\
$\{(2,3),(8,4)\}$ & $(6,1)$ & $(10,2)$ &
$\{(2,4),(4,4)\}$ & $(-2,0)$ & $(6,3)$ \\
$\{(3,1),(12,4)\}$ & $(-9,2)$ & $(15,0)$ &
$\{(6,4),(24,1)\}$ & $(18,2)$ & $(30,0)$ \\
$\{(9,0),(18,0)\}$ & $(-9,0)$ & $(27,0)$ &
$\{(12,2),(12,3)\}$ & $(0,1)$ & $(24,0)$ \\
\hline
\multicolumn{6}{l}{$ (\chi(2),\chi(5))=(1,-1) $}\\*
\cline{1-6}\noalign{\nobreak\vskip\arrayrulewidth\nobreak}
$\{(-24,0),(-12,1)\}$ & $(12,1)$ & $(-36,1)$ &
$\{(-24,1),(-6,1)\}$ & $(-18,0)$ & $(-30,2)$ \\
$\{(-24,4),(12,4)\}$ & $(-36,0)$ & $(-12,3)$ &
$\{(-20,2),(-16,1)\}$ & $(-4,1)$ & $(-36,3)$ \\
$\{(-20,3),(-10,0)\}$ & $(10,2)$ & $(-30,3)$ &
$\{(-18,0),(9,0)\}$ & $(-27,0)$ & $(-9,0)$ \\
$\{(-18,1),(-9,3)\}$ & $(9,2)$ & $(-27,4)$ &
$\{(-18,4),(-9,2)\}$ & $(-9,2)$ & $(-27,1)$ \\
$\{(-16,0),(-8,2)\}$ & $(8,2)$ & $(-24,2)$ &
$\{(-16,4),(-8,0)\}$ & $(8,1)$ & $(-24,4)$ \\
$\{(-12,0),(-6,4)\}$ & $(-6,1)$ & $(-18,4)$ &
$\{(-12,2),(-12,4)\}$ & $(0,2)$ & $(-24,1)$ \\
$\{(-12,3),(12,3)\}$ & $(-24,0)$ & $(0,1)$ &
$\{(-10,1),(-5,0)\}$ & $(-5,1)$ & $(-15,1)$ \\
$\{(-10,2),(-2,0)\}$ & $(-8,2)$ & $(-12,2)$ &
$\{(-10,3),(-5,4)\}$ & $(5,1)$ & $(-15,2)$ \\
$\{(-10,4),(-8,3)\}$ & $(-2,1)$ & $(-18,2)$ &
$\{(-8,1),(-2,4)\}$ & $(-6,2)$ & $(-10,0)$ \\
$\{(-8,4),(2,0)\}$ & $(10,1)$ & $(-6,4)$ &
$\{(-6,0),(6,2)\}$ & $(12,2)$ & $(0,2)$ \\
$\{(-6,2),(24,2)\}$ & $(-30,0)$ & $(18,4)$ &
$\{(-6,3),(0,3)\}$ & $(-6,0)$ & $(-6,1)$ \\
$\{(-5,1),(-4,3)\}$ & $(1,2)$ & $(-9,4)$ &
$\{(-4,0),(8,0)\}$ & $(-12,0)$ & $(4,0)$ \\
$\{(-4,1),(-2,2)\}$ & $(2,1)$ & $(-6,3)$ &
$\{(-4,2),(1,0)\}$ & $(-5,2)$ & $(-3,2)$ \\
$\{(-4,4),(2,1)\}$ & $(6,2)$ & $(-2,0)$ &
$\{(-3,2),(12,2)\}$ & $(-15,0)$ & $(9,4)$ \\
$\{(-3,3),(0,1)\}$ & $(-3,2)$ & $(-3,4)$ &
$\{(-2,1),(-1,2)\}$ & $(1,1)$ & $(-3,3)$ \\
$\{(-2,3),(10,2)\}$ & $(-12,1)$ & $(8,0)$ &
$\{(-1,3),(2,2)\}$ & $(-3,1)$ & $(1,0)$ \\
$\{(0,2),(6,3)\}$ & $(6,1)$ & $(6,0)$ &
$\{(0,4),(3,0)\}$ & $(3,1)$ & $(3,4)$ \\
$\{(1,1),(2,4)\}$ & $(-1,2)$ & $(3,0)$ &
$\{(1,4),(4,1)\}$ & $(3,2)$ & $(5,0)$ \\
$\{(2,3),(4,0)\}$ & $(2,2)$ & $(6,3)$ &
$\{(3,1),(12,1)\}$ & $(-9,0)$ & $(15,2)$ \\
$\{(3,4),(6,4)\}$ & $(-3,0)$ & $(9,3)$ &
$\{(4,2),(8,3)\}$ & $(4,1)$ & $(12,0)$ \\
$\{(4,3),(8,1)\}$ & $(-4,2)$ & $(12,4)$ &
$\{(4,4),(5,3)\}$ & $(-1,1)$ & $(9,2)$ \\
$\{(5,2),(10,4)\}$ & $(5,2)$ & $(15,1)$ &
$\{(6,0),(6,1)\}$ & $(0,1)$ & $(12,1)$ \\
$\{(8,2),(10,0)\}$ & $(-2,2)$ & $(18,2)$ &
$\{(8,4),(16,3)\}$ & $(-8,1)$ & $(24,2)$ \\
$\{(9,1),(18,2)\}$ & $(9,1)$ & $(27,3)$ &
$\{(9,4),(18,3)\}$ & $(-9,1)$ & $(27,2)$ \\
$\{(10,1),(20,0)\}$ & $(-10,1)$ & $(30,1)$ &
$\{(10,3),(20,1)\}$ & $(-10,2)$ & $(30,4)$ \\
$\{(12,0),(24,3)\}$ & $(-12,2)$ & $(36,3)$ &
$\{(16,2),(20,4)\}$ & $(4,2)$ & $(36,1)$ \\
\hline
\multicolumn{6}{l}{$ (\chi(2),\chi(5))=(1,1) $}\\*
\cline{1-6}\noalign{\nobreak\vskip\arrayrulewidth\nobreak}
$\{(-24,0),(12,0)\}$ & $(-36,0)$ & $(-12,0)$ &
$\{(-24,1),(-12,2)\}$ & $(12,1)$ & $(-36,3)$ \\
$\{(-24,4),(-12,3)\}$ & $(-12,1)$ & $(-36,2)$ &
$\{(-20,0),(-16,1)\}$ & $(4,1)$ & $(-36,1)$ \\
$\{(-20,1),(-10,3)\}$ & $(10,2)$ & $(-30,4)$ &
$\{(-20,4),(-10,2)\}$ & $(-10,2)$ & $(-30,1)$ \\
$\{(-18,0),(9,0)\}$ & $(-27,0)$ & $(-9,0)$ &
$\{(-18,1),(-9,3)\}$ & $(9,2)$ & $(-27,4)$ \\
$\{(-18,4),(-9,2)\}$ & $(-9,2)$ & $(-27,1)$ &
$\{(-16,0),(8,0)\}$ & $(-24,0)$ & $(-8,0)$ \\
$\{(-16,4),(-8,2)\}$ & $(-8,2)$ & $(-24,1)$ &
$\{(-12,0),(-12,4)\}$ & $(0,1)$ & $(-24,4)$ \\
$\{(-12,1),(-6,1)\}$ & $(-6,0)$ & $(-18,2)$ &
$\{(-10,0),(-8,3)\}$ & $(-2,2)$ & $(-18,3)$ \\
$\{(-10,1),(-5,3)\}$ & $(5,2)$ & $(-15,4)$ &
$\{(-10,4),(-5,2)\}$ & $(-5,2)$ & $(-15,1)$ \\
$\{(-8,0),(10,0)\}$ & $(-18,0)$ & $(2,0)$ &
$\{(-8,1),(-2,4)\}$ & $(-6,2)$ & $(-10,0)$ \\
$\{(-8,4),(-4,3)\}$ & $(-4,1)$ & $(-12,2)$ &
$\{(-6,0),(6,2)\}$ & $(12,2)$ & $(0,2)$ \\
$\{(-6,2),(24,2)\}$ & $(-30,0)$ & $(18,4)$ &
$\{(-6,3),(6,1)\}$ & $(-12,2)$ & $(0,4)$ \\
$\{(-6,4),(-3,3)\}$ & $(-3,1)$ & $(-9,2)$ &
$\{(-4,0),(-2,2)\}$ & $(2,2)$ & $(-6,2)$ \\
$\{(-4,1),(-2,0)\}$ & $(-2,1)$ & $(-6,1)$ &
$\{(-4,2),(-1,3)\}$ & $(3,1)$ & $(-5,0)$ \\
$\{(-4,4),(1,0)\}$ & $(5,1)$ & $(-3,4)$ &
$\{(-3,2),(12,2)\}$ & $(-15,0)$ & $(9,4)$ \\
$\{(-2,1),(1,4)\}$ & $(-3,2)$ & $(-1,0)$ &
$\{(-2,3),(-1,2)\}$ & $(-1,1)$ & $(-3,0)$ \\
$\{(0,1),(3,1)\}$ & $(-3,0)$ & $(3,2)$ &
$\{(0,2),(6,4)\}$ & $(6,2)$ & $(6,1)$ \\
$\{(0,3),(3,0)\}$ & $(3,2)$ & $(3,3)$ &
$\{(0,4),(6,3)\}$ & $(-6,1)$ & $(6,2)$ \\
$\{(1,1),(2,3)\}$ & $(1,2)$ & $(3,4)$ &
$\{(2,0),(10,2)\}$ & $(8,2)$ & $(12,2)$ \\
$\{(2,1),(2,4)\}$ & $(0,2)$ & $(4,0)$ &
$\{(2,2),(4,3)\}$ & $(2,1)$ & $(6,0)$ \\
$\{(3,4),(12,4)\}$ & $(-9,0)$ & $(15,3)$ &
$\{(4,0),(5,1)\}$ & $(1,1)$ & $(9,1)$ \\
$\{(4,1),(8,3)\}$ & $(4,2)$ & $(12,4)$ &
$\{(4,2),(5,0)\}$ & $(-1,2)$ & $(9,2)$ \\
$\{(4,4),(8,2)\}$ & $(-4,2)$ & $(12,1)$ &
$\{(5,4),(10,3)\}$ & $(-5,1)$ & $(15,2)$ \\
$\{(6,0),(12,1)\}$ & $(6,1)$ & $(18,1)$ &
$\{(8,1),(16,2)\}$ & $(8,1)$ & $(24,3)$ \\
$\{(8,4),(16,3)\}$ & $(-8,1)$ & $(24,2)$ &
$\{(9,1),(18,2)\}$ & $(9,1)$ & $(27,3)$ \\
$\{(9,4),(18,3)\}$ & $(-9,1)$ & $(27,2)$ &
$\{(10,1),(20,2)\}$ & $(10,1)$ & $(30,3)$ \\
$\{(10,4),(20,3)\}$ & $(-10,1)$ & $(30,2)$ &
$\{(12,3),(24,3)\}$ & $(-12,0)$ & $(36,1)$ \\
\hline\noalign{\vskip 8pt}
\caption{{\small  The 52 pairs in $\mathcal B$ for each case in Lemma~\ref{lem:char}, with their difference representatives and sums.}}
\label{tab:11}
\label{tab:remaining-pairs}
\end{longtable}}

\end{proof}

\begin{lemma}\label{lem:gauss}
If $p=16d^2+1$ is prime with $d\ge1$, then there exists a skew starter in $\Z_{p}\times\Z_5$.
\end{lemma}

\begin{proof}
Set $h=4d$ and $m=2d$. Then $h=2m$, $p=4m^2+1$, and $h^2=-1$ in $\Z_p$. For $1\le i\le m$ and $0\le j<d$, define $u_{ij}=i+hj$ and $v_{ij}=u_{ij}+m(h+1)$.
Let
$$\mathcal A=\bigcup_{\substack{1\le i\le m,\ 0\le j<d\\(i,j)\ne(1,0)}}
 (\mathcal{L}(u_{ij},hu_{ij})\cup \mathcal{L}(-hu_{ij},-v_{ij})
 \cup \mathcal{L}(v_{ij},hv_{ij})\cup \mathcal{L}(-hv_{ij},-u_{ij})).$$
Let $\mathcal B$ be the family of $22$ pairs in Table~\ref{tab:22}. We show that $\mathcal A\cup\mathcal B$ is a skew starter in $\Z_p\times\Z_5$.

By definition, $u_{1,0}=1$. The identities $2m=h$ and $h^2=-1$ give $2v_{1,0}=2(1+m(h+1))=h+1$, so $v_{1,0}=(h+1)/2$. To verify that $\mathcal A\cup\mathcal B$ partitions $(\Z_p\times\Z_5)\setminus\{(0,0)\}$, first note that $-v_{ij}=(m+1-i)+h(m-1-j)$ in $\Z_p$ for $1\le i\le m$ and $0\le j<d$. Hence
$$\bigcup_{\substack{1\le i\le m\\0\le j<d}}\{u_{ij},-v_{ij}\}=\bigcup_{s=0}^{m-1}\{hs+1,\ldots,hs+m\}.$$
For $1\le r\le m$ and $0\le s<m$, we have $h(r+hs)=hr-s$ in $\Z_p$. Applying this identity to the preceding union gives
$$\bigcup_{\substack{1\le i\le m\\0\le j<d}}\{hu_{ij},-hv_{ij}\}=\bigcup_{s=0}^{m-1}\{hs+m+1,\ldots,h(s+1)\}.$$
Hence
$$\bigcup_{\substack{1\le i\le m\\0\le j<d}}\pm\{u_{ij},v_{ij},hu_{ij},hv_{ij}\}=\bigcup_{s=0}^{m-1}\pm\{hs+1,\ldots,h(s+1)\}=\pm\{1,\ldots,(p-1)/2\}=\Z_p^*.$$
By Lemma \ref{lem:lift} the elements occurring in the pairs of $\mathcal A$ are
$$\bigcup_{\substack{1\le i\le m,\ 0\le j<d\\(i,j)\ne(1,0)}}(\pm\{u_{ij},hu_{ij},v_{ij},hv_{ij}\})\times \Z_5
=(\Z_p^*\setminus \pm\{1,h,(h+1)/2,(h-1)/2\})\times \Z_5.$$
The $22$ pairs in $\mathcal B$ cover $(\pm\{1,h,(h+1)/2,(h-1)/2\}\times \Z_5)\cup(\{0\}\times \Z_5^*)$. Thus the pairs in $\mathcal A\cup\mathcal B$ partition the required set.

For the difference condition, use $v_{ij}=u_{ij}+m(h+1)$ and $h^2=-1$ to obtain
\begin{align*}
 hu_{ij}-v_{ij}&=(h-1)(u_{ij}+hm), & hv_{ij}-u_{ij}&=(h-1)(u_{ij}+m),\\
 hu_{ij}+v_{ij}&=(h+1)(u_{ij}+m),  & hv_{ij}+u_{ij}&=(h+1)(u_{ij}+hm).
\end{align*}
For each fixed $j$, the integers $u_{ij}$ and $u_{ij}+m$ together fill the interval from $hj+1$ to $h(j+1)$. Since $hd=m^2$ and $hm=2m^2$, we have
$$\begin{aligned}
\bigcup_{\substack{1\le i\le m\\0\le j<d}}\{u_{ij},u_{ij}+m\}=\{1,\ldots,m^2\},\qquad
\bigcup_{\substack{1\le i\le m\\0\le j<d}}\{u_{ij}+hm,v_{ij}\}=\{2m^2+1,\ldots,3m^2\}.
\end{aligned}$$
Taking negatives modulo $4m^2+1$ gives the two remaining intervals, $\{3m^2+1,\ldots,4m^2\}$ and $\{m^2+1,\ldots,2m^2\}$, respectively.
It follows that
$$\bigcup_{\substack{1\le i\le m\\0\le j<d}}\pm\{u_{ij},u_{ij}+m,v_{ij},u_{ij}+hm\}=\Z_p^*.$$
Since $(h-1)(h+1)=-2$, both factors are units. By Lemma \ref{lem:lift}, the differences of the pairs in $\mathcal A$ are precisely the elements of
\begin{align*}
&\bigcup_{\substack{1\le i\le m,\ 0\le j<d\\(i,j)\ne(1,0)}}(\pm\{(h-1)u_{ij},hu_{ij}-v_{ij},(h-1)v_{ij},hv_{ij}-u_{ij}\}\times \{0\})\\
&\ \ \ \ \ \ \ \ \ \ \ \ \ \cup(\pm\{(h+1)u_{ij},hu_{ij}+v_{ij},(h+1)v_{ij},hv_{ij}+u_{ij}\}\times \{1,2,3,4\}).\\
=&\bigcup_{\substack{1\le i\le m,\ 0\le j<d\\(i,j)\ne(1,0)}}(\pm(h-1)\{u_{ij},u_{ij}+hm,v_{ij},u_{ij}+m\}\times \{0\})\\
&\ \ \ \ \ \ \ \ \ \ \ \ \ \cup(\pm(h+1)\{u_{ij},u_{ij}+m,v_{ij},u_{ij}+hm\}\times \Z_5^*)\\
=&(\Z_p^*\times \Z_5)\setminus \mathcal{T}_1
\end{align*}
where $$\mathcal{T}_1=((\pm\{h-1,(h-1)/2,1,(h-3)/2\})\times\{0\})\cup((\pm\{h+1,(3h+1)/2,h,(h+1)/2\})\times\Z_5^*).$$
By Table~\ref{tab:22}, the differences of the pairs in $\mathcal B$ are precisely the elements of $\mathcal{T}_1\cup(\{0\}\times \Z_5^*)$. Thus the differences of the pairs in $\mathcal A\cup\mathcal B$ comprise every element of $(\Z_p\times\Z_5)\setminus\{(0,0)\}$ exactly once.

For the skew condition, the preceding calculation and Lemma~\ref{lem:lift} show that the sums of the pairs in $\mathcal A$ and their negatives form $(\Z_p^*\times \Z_5)\setminus \mathcal{T}_2$, where
$$\mathcal{T}_2=(\pm\{h+1,(3h+1)/2,h,(h+1)/2\}\times\{0\})\cup(\pm\{h-1,(h-1)/2,1,(h-3)/2\}\times\Z_5^*).$$
By Table~\ref{tab:22}, the sums of the pairs in $\mathcal B$ and their negatives are precisely the elements of $\mathcal{T}_2\cup(\{0\}\times \Z_5^*)$. Thus the sums of the pairs in $\mathcal A\cup\mathcal B$ and their negatives comprise every element of $(\Z_p\times\Z_5)\setminus\{(0,0)\}$ exactly once.

\setlength{\LTcapwidth}{\textwidth}
\begin{longtable}{lcc|lcc}
\hline
Pair & \shortstack{Difference} & Sum&
Pair & \shortstack{Difference} & Sum\\
\hline
$\{(1,1),(-h,2)\}$ & $(-h-1,1)$ & $(1-h,3)$ &
$\{(1,2),(-h,4)\}$ & $(-h-1,2)$ & $(1-h,1)$ \\
$\{(1,4),(-h,3)\}$ & $(1+h,1)$ & $(1-h,2)$ &
$\{(1,0),(\frac{h-1}{2},0)\}$ & $(\frac{h-3}{2},0)$ & $(\frac{h+1}{2},0)$ \\
$\{(1,3),(\frac{1-h}{2},4)\}$ & $(-\frac{1+h}{2},1)$ & $(\frac{3-h}{2},2)$ &
$\{(h,0),(\frac{1+h}{2},0)\}$ & $(\frac{h-1}{2},0)$ & $(\frac{3h+1}{2},0)$ \\
$\{(h,1),(-\frac{1+h}{2},3)\}$ & $(-\frac{1+3h}{2},2)$ & $(\frac{h-1}{2},4)$ &
$\{(h,2),(-\frac{1+h}{2},1)\}$ & $(\frac{3h+1}{2},1)$ & $(\frac{h-1}{2},3)$ \\
$\{(h,3),(-\frac{1+h}{2},4)\}$ & $(-\frac{1+3h}{2},1)$ & $(\frac{h-1}{2},2)$ &
$\{(h,4),(0,1)\}$ & $(-h,2)$ & $(h,0)$ \\
$\{(-1,0),(-h,0)\}$ & $(h-1,0)$ & $(-1-h,0)$ &
$\{(-1,1),(\frac{h-1}{2},3)\}$ & $(\frac{h+1}{2},2)$ & $(\frac{h-3}{2},4)$ \\
$\{(-1,3),(\frac{h-1}{2},4)\}$ & $(\frac{h+1}{2},1)$ & $(\frac{h-3}{2},2)$ &
$\{(-1,4),(\frac{h-1}{2},2)\}$ & $(-\frac{h+1}{2},2)$ & $(\frac{h-3}{2},1)$ \\
$\{(-1,2),(0,2)\}$ & $(1,0)$ & $(-1,4)$ &
$\{(-h,1),(\frac{1+h}{2},3)\}$ & $(\frac{1+3h}{2},2)$ & $(\frac{1-h}{2},4)$ \\
$\{(\frac{1+h}{2},4),(-\frac{1+h}{2},2)\}$ & $(1+h,2)$ & $(0,1)$ &
$\{(\frac{1+h}{2},1),(\frac{1-h}{2},2)\}$ & $(-h,1)$ & $(1,3)$ \\
$\{(\frac{1+h}{2},2),(\frac{1-h}{2},0)\}$ & $(h,2)$ & $(1,2)$ &
$\{(\frac{h-1}{2},1),(-\frac{1+h}{2},0)\}$ & $(h,1)$ & $(-1,1)$ \\
$\{(\frac{1-h}{2},1),(\frac{1-h}{2},3)\}$ & $(0,2)$ & $(1-h,4)$ &
$\{(0,3),(0,4)\}$ & $(0,1)$ & $(0,2)$ \\
\hline\noalign{\vskip 8pt}
\caption{Pairs in $\mathcal B$ in Lemma~\ref{lem:gauss}, with their difference representatives and sums.}
\label{tab:22}
\end{longtable}
\end{proof}

\begin{lemma}\label{lem:five}
Let $p\equiv5\pmod{12}$ be prime. If $p-1$ has an odd prime divisor, then there exists a skew starter in $\Z_p\times\Z_5$.
\end{lemma}

\begin{proof}
Since $4\mid p-1$, choose an element $z\in\Z_p^*$ of order $4$. For $b\in\Z_p^*$, write $\mathcal O(b)=b\langle z\rangle=\{b,zb,-b,-zb\}$ for the rotation orbit of $b$.
Choose an odd prime divisor $\ell$ of $p-1$. Since $3\nmid p-1$, we have $\ell\ge5$. By Appendix~\ref{app:five-orbits}, we can choose an element $w$ of order $\ell$ so that
$$ b_1=1,\quad b_2=-\frac{1+w}{1-z},\quad
 b_3=\frac{1-w}{1-z},\quad b_4=-w,\quad b_5=1-w$$
belong to five distinct rotation orbits $\mathcal O(b_1),\ldots,\mathcal O(b_5)$. Set $U=\bigcup_{j=1}^5\mathcal O(b_j)$. Since $z^2=-1$, we have
$$\begin{aligned}
U=&\pm\{1,z,\frac{1+w}{1-z},\frac{z(1+w)}{1-z},\frac{1-w}{1-z},\frac{z(1-w)}{1-z},w,zw,1-w,z(1-w)\},\\
(1-z)U=&(1+z)U=\pm\{1-z,\ 1+z,\ 1+w,\ z(1+w),\ 1-w,\ z(1-w),\\
&\qquad\qquad w(1-z),\ w(1+z),\
(1-z)(1-w),\ (1+z)(1-w)\}.
\end{aligned}$$

For $b\in\mathbb Z_p^*$, let
$$\begin{aligned}
 \mathcal M(b)=\{&
 \{(b,1),(zb,3)\},\ \{(b,2),(-zb,4)\},\ \{(b,3),(-zb,1)\},\ \{(b,4),(zb,2)\},\\
 &\{(zb,1),(-b,2)\},\ \{(zb,4),(-b,3)\},\ \{(-b,1),(-zb,2)\},\ \{(-b,4),(-zb,3)\}\}.
\end{aligned}$$
We obtain
$$\begin{aligned}
 \bigcup_{\{u,v\}\in\mathcal M(b)}\{u,v\}
   &=\mathcal O(b)\times\Z_5^*,\\
 \{\pm(u-v):\{u,v\}\in\mathcal M(b)\}
   &=(1-z)\mathcal O(b)\times\Z_5^*,\\
 \{\pm(u+v):\{u,v\}\in\mathcal M(b)\}
   &=(1+z)\mathcal O(b)\times\Z_5^*.
\end{aligned}$$
Choose a set $B_z$ of representatives for the cosets of $\langle z\rangle$ in $\mathbb Z_p^*$ with $b_1,\ldots,b_5\in B_z$. Then the pairs in $\bigcup_{b\in B_z}\mathcal M(b)$, their differences, and their sums together with their negatives cover $\mathbb Z_p^*\times\mathbb Z_5^*$ exactly once.

Let $B_w$ be a set of representatives for the cosets of
$\langle-w\rangle$ in $\mathbb Z_p^*$, with $1\in B_w$. Set
$$ \mathcal S=
 \bigl\{\{aw^{2j},-aw^{2j+1}\}:
       a\in B_w,\ 0\le j<\ell\bigr\}.$$
The family $\mathcal S$ is a skew starter in $\Z_p$. Since $\ell$ is odd, $(-w)^\ell=-1$ and $\langle-w\rangle =\langle w\rangle\cup(-\langle w\rangle)$. As $j$ ranges from $0$ to $\ell-1$, each of $w^{2j}$ and $w^{2j+1}$ runs through $\langle w\rangle$ exactly once. Thus the pairs in $\mathcal S$ partition $\Z_p^*$. Moreover, $\{\pm aw^{2j}:a\in B_w,\ 0\le j<\ell\}=\mathbb Z_p^*$. The differences from $\mathcal S$ have the form $\pm aw^{2j}(1+w)$, and the sums have the form $aw^{2j}(1-w)$. Thus the differences and the sums together with their negatives each exhaust $\mathbb Z_p^*$ exactly once. Taking $a=1$ and $j=0$ yields $\{1,-w\}\in\mathcal S$.

Let
$$\mathcal A=
\left\{\{(x,0),(y,0)\}:\{x,y\}\in \mathcal{S}\setminus\{\{1,-w\}\}\right\}
\cup \bigcup_{b\in B_z\setminus\{b_1,\ldots,b_5\}}\mathcal M(b).$$
Let $\mathcal B$ consist of the $43$ pairs listed in Table~\ref{tab:five}. We claim that $\mathcal A\cup\mathcal B$ is a skew starter in $\Z_p\times\Z_5$.

We first show that the pairs in $\mathcal A\cup\mathcal B$ partition $(\Z_p\times\Z_5)\setminus\{(0,0)\}$. The elements occurring in the pairs of $\mathcal A$ are
$(\Z_p^*\times \Z_5)\setminus (\{(1,0),(-w,0)\}\cup(U\times\Z_5^*)).$
By Table~\ref{tab:five}, the $43$ pairs in $\mathcal B$ cover
$\{(1,0),(-w,0)\}\cup(U\times\Z_5^*)\cup(\{0\}\times \Z_5^*)$. Thus the pairs in $\mathcal A\cup\mathcal B$ partition the required set.

We next verify the difference condition. The differences of the pairs in $\mathcal A$ are precisely the elements of
$(\Z_p^*\times \Z_5)\setminus (\{\pm(1+w,0)\}\cup((1-z)U\times\Z_5^*)).$ By Table~\ref{tab:five}, the differences of the pairs in $\mathcal B$ form the set $\{\pm(1+w,0)\}\cup((1-z)U\times\Z_5^*)\cup(\{0\}\times \Z_5^*)$. Thus the differences of the pairs in $\mathcal A\cup\mathcal B$ comprise every element of $(\Z_p\times\Z_5)\setminus\{(0,0)\}$ exactly once.

It remains to verify the skew condition. The sums of the pairs in $\mathcal A$ and their negatives are
$(\Z_p^*\times \Z_5)\setminus (\{\pm(1-w,0)\}\cup((1+z)U\times\Z_5^*)).$ By Table~\ref{tab:five}, the sums of the pairs in $\mathcal B$ and their negatives are precisely the elements of $\{\pm(1-w,0)\}\cup((1+z)U\times\Z_5^*)\cup(\{0\}\times \Z_5^*)$. Thus the sums of the pairs in $\mathcal A\cup\mathcal B$ and their negatives comprise every element of $(\Z_p\times\Z_5)\setminus\{(0,0)\}$ exactly once.

\setlength{\LTcapwidth}{\textwidth}
\begin{longtable}{lcc}
\hline
Pair & \shortstack{Difference} & Sum\\
\hline
$\{(w-1,1),(z(w-1),3)\}$ & $((z-1)(w-1),2)$ & $((1+z)(w-1),4)$ \\
$\{(w-1,2),(z(w-1),1)\}$ & $((1-z)(w-1),1)$ & $((1+z)(w-1),3)$ \\
$\{(w-1,3),(z(1-w),4)\}$ & $((1+z)(1-w),1)$ & $((1-z)(w-1),2)$ \\
$\{(w-1,4),(0,3)\}$ & $(w-1,1)$ & $(w-1,2)$ \\
$\{(w,1),(-zw,3)\}$ & $(-(1+z)w,2)$ & $((1-z)w,4)$ \\
$\{(w,2),(1,0)\}$ & $(w-1,2)$ & $(w+1,2)$ \\
$\{(w,3),(-zw,4)\}$ & $(-(1+z)w,1)$ & $((1-z)w,2)$ \\
$\{(w,4),(zw,3)\}$ & $((1-z)w,1)$ & $((1+z)w,2)$ \\
$\{((1+z)(w-1)/2,1),((1+z)(1+w)/2,2)\}$ & $(1+z,1)$ & $(w(1+z),3)$ \\
$\{((1+z)(w-1)/2,2),((1-z)(1-w)/2,4)\}$ & $(1-w,2)$ & $(z(w-1),1)$ \\
$\{((1+z)(w-1)/2,3),((1+z)(1-w)/2,1)\}$ & $((1+z)(w-1),2)$ & $(0,4)$ \\
$\{((1+z)(w-1)/2,4),(-(1+z)(1+w)/2,2)\}$ & $(w(1+z),2)$ & $(-(1+z),1)$ \\
$\{((1-z)(w-1)/2,1),(-(1-z)(1+w)/2,2)\}$ & $(-(1-z)w,1)$ & $(-(1-z),3)$ \\
$\{((1-z)(w-1)/2,2),((1-z)(w-1)/2,4)\}$ & $(0,2)$ & $((1-z)(w-1),1)$ \\
$\{((1-z)(w-1)/2,3),((1+z)(1-w)/2,4)\}$ & $(1-w,1)$ & $(z(1-w),2)$ \\
$\{((1+z)(1+w)/2,1),((1-z)(1+w)/2,3)\}$ & $(-z(1+w),2)$ & $(1+w,4)$ \\
$\{((1+z)(1+w)/2,3),(-(1-z)(1+w)/2,1)\}$ & $(1+w,2)$ & $(z(1+w),4)$ \\
$\{((1+z)(1+w)/2,4),((1-z)(1+w)/2,2)\}$ & $(z(1+w),2)$ & $(1+w,1)$ \\
$\{((1-z)(1+w)/2,1),((1-z)(1-w)/2,3)\}$ & $(-w(1-z),2)$ & $(1-z,4)$ \\
$\{((1-z)(1+w)/2,4),((1-z)(1-w)/2,2)\}$ & $(w(1-z),2)$ & $(1-z,1)$ \\
$\{(-1,1),(-z,3)\}$ & $(1-z,2)$ & $(-(1+z),4)$ \\
$\{(-1,2),(-z,1)\}$ & $(z-1,1)$ & $(-(1+z),3)$ \\
$\{(-1,3),(-z,4)\}$ & $(1-z,1)$ & $(-(1+z),2)$ \\
$\{(-1,4),(z,3)\}$ & $(-(1+z),1)$ & $(z-1,2)$ \\
$\{(z(w-1),2),(1-w,4)\}$ & $((1+z)(1-w),2)$ & $((z-1)(w-1),1)$ \\
$\{(z(w-1),4),(1-w,3)\}$ & $((1+z)(w-1),1)$ & $((z-1)(w-1),2)$ \\
$\{(zw,1),(z,2)\}$ & $(z(1-w),1)$ & $(z(w+1),3)$ \\
$\{(zw,2),(z,4)\}$ & $(z(1-w),2)$ & $(z(w+1),1)$ \\
$\{(zw,4),(-w,3)\}$ & $((1+z)w,1)$ & $(w(z-1),2)$ \\
$\{(-z,2),(-zw,1)\}$ & $(z(w-1),1)$ & $(-z(1+w),3)$ \\
$\{(0,1),(0,2)\}$ & $(0,1)$ & $(0,3)$ \\
$\{(0,4),(z(1-w),2)\}$ & $(-z(1-w),2)$ & $(z(1-w),1)$ \\
$\{(z,1),(-zw,2)\}$ & $(-z(w+1),1)$ & $(z(1-w),3)$ \\
$\{(z(1-w),1),(1-w,2)\}$ & $((1-z)(1-w),1)$ & $((1+z)(1-w),3)$ \\
$\{(z(1-w),3),(1-w,1)\}$ & $((z-1)(1-w),2)$ & $((1+z)(1-w),4)$ \\
$\{(1,1),(-w,0)\}$ & $(1+w,1)$ & $(1-w,1)$ \\
$\{(1,2),(-w,2)\}$ & $(-(1+w),0)$ & $(1-w,4)$ \\
$\{(1,3),(-w,4)\}$ & $(-(1+w),1)$ & $(1-w,2)$ \\
$\{(1,4),(-w,1)\}$ & $(-(1+w),2)$ & $(1-w,0)$ \\
$\{(-(1-z)(1+w)/2,3),((1-z)(1-w)/2,1)\}$ & $(-(1-z),2)$ & $(-w(1-z),4)$ \\
$\{(-(1-z)(1+w)/2,4),(-(1+z)(1+w)/2,3)\}$ & $(z(1+w),1)$ & $(-(1+w),2)$ \\
$\{(-(1+z)(1+w)/2,1),((1+z)(1-w)/2,3)\}$ & $(1+z,2)$ & $(-w(1+z),4)$ \\
$\{(-(1+z)(1+w)/2,4),((1+z)(1-w)/2,2)\}$ & $(-(1+z),2)$ & $(-w(1+z),1)$ \\
\hline\noalign{\vskip 8pt}
\caption{Pairs in $\mathcal B$ in Lemma~\ref{lem:five}, with their difference representatives and sums.}
\label{tab:five}
\end{longtable}
\end{proof}

\begin{proof}[\textbf{Proof of Theorem~\ref{thm:main}}]
In $\Z_5$ the two pair sums would add to
$1+2+3+4=0$, so their sums and negatives could not cover $\Z_5^*$. Together with Lemma~\ref{lem:necessary}, this proves necessity.

For sufficiency, note that $\gcd(v,6)=1$ if and only if $\gcd(v,150)\in\{1,5,25\}$. We first establish the existence of a skew starter in $\Z_{5p}$ for each prime $p>5$. For $p=7,11,13$, a skew starter in $\Z_{5p}$ is given in \cite[Lemma 2.4]{cgz}. For $p=23$, the following pairs form a skew starter in $\Z_{5p}$.
\begin{center}
\begin{tabular}{lllllllll}
$\{25,65\}$ & $\{95,40\}$ & $\{50,15\}$ & $\{75,80\}$ & $\{100,30\}$ & $\{55,5\}$&
$\{35,45\}$ & $\{105,20\}$ \\ $\{85,60\}$ & $\{110,10\}$ & $\{96,57\}$ & $\{6,17\}$&
$\{31,92\}$ & $\{56,52\}$ & $\{81,12\}$ & $\{106,87\}$ \\ $\{16,47\}$ & $\{41,7\}$&
$\{66,82\}$ & $\{27,44\}$ & $\{67,19\}$ & $\{107,109\}$ & $\{32,84\}$ & $\{72,59\}$\\
$\{112,34\}$ & $\{37,9\}$ & $\{77,99\}$ & $\{2,74\}$ & $\{33,86\}$ & $\{73,61\}$&
$\{113,36\}$ & $\{38,11\}$ \\ $\{78,101\}$ & $\{3,76\}$ & $\{43,51\}$ & $\{83,26\}$&
$\{8,1\}$ & $\{79,23\}$ & $\{104,98\}$ & $\{14,58\}$ \\ $\{39,18\}$ & $\{64,93\}$&
$\{89,53\}$ & $\{114,13\}$ & $\{24,88\}$ & $\{49,48\}$ & $\{42,62\}$ & $\{90,108\}$\\
$\{91,94\}$ & $\{28,111\}$ & $\{70,4\}$ & $\{46,22\}$ & $\{71,97\}$ & $\{102,69\}$&
$\{68,21\}$ & $\{29,103\}$ \\ $\{54,63\}$ &  &  &&&&& \\
\end{tabular}
\end{center}
Since $\Z_{5p}$ is isomorphic to $\Z_p\times\Z_5$, Lemma~\ref{lem:eis} covers $p\equiv1\pmod6$ with $p\ge19$, and Lemma~\ref{lem:char} covers $p\equiv11\pmod{12}$ with $p\ge47$. Suppose $p\equiv5\pmod{12}$, $p\ge17$, and $p-1$ is a power of $2$. Write $p-1=2^k$. The primality of $p$ forces $k$ to be a power of $2$ with $k\ge4$. Hence $p=16d^2+1$ with $d=2^{k/2-2}$, so Lemma~\ref{lem:gauss} applies. If instead $p\equiv5\pmod{12}$, $p\ge29$, and $p-1$ has an odd prime divisor, Lemma~\ref{lem:five} applies. Now suppose $\gcd(v,150)=5$ and $v>5$. Write $v=5p_1\cdots p_r$, where $r\ge1$ and $p_1,\ldots,p_r$ are primes at least $7$, possibly with repetitions. Lemma~\ref{lem:prime} gives a skew starter in $\Z_{p_i}$ for $i=2,3,\ldots,r$. Starting with a skew starter in $\Z_{5p_1}$ and applying Lemma~\ref{lem:product} successively gives a skew starter in $\Z_v$. The cases $\gcd(v,150)=1$ or $25$ follow from Lemma~\ref{lem:cgz}.
\end{proof}

\section{Applications}\label{sec-applications}

\subsection{Cyclic skew Room squares}
We now apply Theorem \ref{thm:main} to cyclic skew Room squares. Let $X$ be a set of $v+1$ symbols. A \emph{Room square of side $v$} is a $v\times v$ array $M$ whose cells are either empty or contain an unordered pair of distinct symbols from $X$, such that each symbol occurs exactly once in every row and column of $M$, and every unordered pair of distinct symbols from $X$ occurs in exactly one cell of $M$. A Room square of side $v$ is \emph{skew} if for every pair of cells $(i,j)$ and $(j,i)$ with $i\neq j$, exactly one of them is filled. A skew Room square of side $v$ exists if and only if $v$ is odd and $v\not\in\{3,5\}$~\cite{s1981}.

Taking $X=\Z_v\cup\{\infty\}$ and indexing the rows and columns of a Room square $M$ by $\Z_v$, we say that $M$ is \emph{cyclic} if
$$
M_{ii}=\{\infty,i\}\qquad(i\in\Z_v)
$$
and
$$
M_{i+1,j+1}=\{x+1:x\in M_{ij}\}
\qquad(i,j\in\Z_v),
$$
where the arithmetic is performed modulo $v$ and $\infty+1=\infty$.

Theorem~\ref{thm:main} supplies the skew starter used in the following construction.

\begin{theorem}
A cyclic skew Room square of side $v$ exists for every $v\ge7$ with $\gcd(v,6)=1$.
\end{theorem}

\begin{proof}
Let $\mathcal{S}$ be a skew starter in $\mathbb{Z}_v$. We construct a $v\times v$ array $M$ on $\Z_v\cup\{\infty\}$ with rows and columns indexed by $\mathbb{Z}_v$, with all arithmetic performed modulo $v$. For each $g\in\mathbb{Z}_v$, place $\{\infty,g\}$ in the cell $(g,g)$. For each $\{x,y\}\in\mathcal{S}$ and each $g\in\mathbb{Z}_v$, place $\{g+x,g+y\}$ in the cell $(g,\;g+\frac{x+y}{2})$. Since $\mathcal{S}$ is a skew starter, $x+y\neq 0$ for every $\{x,y\}\in\mathcal{S}$, so these cells are off the diagonal.

Because the pairs in $\mathcal{S}$ partition $\mathbb{Z}_v^*$, each row of $M$ contains every symbol exactly once. For a fixed column $h$, the pair $\{h+\frac{x-y}{2},h-\frac{x-y}{2}\}$ occurs in the cell $(h-\frac{x+y}{2},h)$; hence the difference condition implies that each column of $M$ contains every symbol exactly once. The difference condition also ensures that every unordered pair of distinct finite symbols from $\mathbb{Z}_v$ occurs in exactly one cell, while the pairs $\{\infty,g\}$ occur precisely in the diagonal cells $(g,g)$. The skew condition implies that $\{\frac{x+y}{2}:\{x,y\}\in\mathcal{S}\}$ and its negative partition $\mathbb{Z}_v^*$; hence, for every $i\neq j$, exactly one of the two transposed cells $(i,j)$ and $(j,i)$ is nonempty. Finally, shifting both indices by $1$ shifts the finite entries by $1$, so $M$ is cyclic. Hence $M$ is a cyclic skew Room square of side $v$, and the conclusion follows from Theorem~\ref{thm:main}.
\end{proof}

\subsection{Hamilton path tournament designs}
Let $n\ge2$ be even. A \emph{Hamilton path tournament design on $n$ teams} is an $(n/2)\times(n-1)$ array whose entries are unordered pairs from an $n$-element set $V$, such that:
\begin{enumerate}
\item every unordered pair of distinct elements of $V$ occurs in exactly one cell;
\item each column is a partition of $V$ into $n/2$ unordered pairs;
\item the pairs in each row form the edge set of a Hamilton path on $V$.
\end{enumerate}
Rows represent stadiums, columns represent rounds, and each cell specifies the two teams meeting at that stadium in that round.

The Hamilton path tournament design on two teams is trivial, and no design exists on four or six teams. Designs on eight and ten teams are known; Dinitz and Dinitz \cite{dd} give an enumeration of the ten-team designs. Horton \cite{H} proved the existence of Hamilton path tournament designs on $n$ teams when $n$ is even and is divisible by none of $4,6,10$. Ikebe and Tamura \cite{it} constructed Hamilton path tournament designs on $2^k$ teams for $k\ge3$. We follow Horton's approach~\cite{H} to give an explicit construction from a skew starter.

\begin{lemma}\label{lem:H}
If a skew starter exists in $\Z_v$, then a Hamilton path tournament design exists on $2v$ teams.
\end{lemma}

\begin{proof}
The case $v=1$ is immediate. Assume $v>1$. Since a starter
partitions the $v-1$ nonzero elements into pairs, we may write
$v=2n+1$. Let
$\mathcal S=\{\{x_i,y_i\}:1\le i\le n\}$ be a skew starter in
$\Z_v$, and put $s_i=x_i+y_i$. On the vertex set
$V=\Z_v\times\{0,1\}$, we construct two decompositions of the complete graph
$K_{2v}$, one into Hamilton paths and the other into perfect
matchings, such that each path and each matching have exactly
one edge in common.

For $1\le i\le n$, put $a_i=n+1-i$ and let
$\epsilon_i\in\{0,1\}$ satisfy $\epsilon_i\equiv i-1\pmod 2$.
Define the ordered blocks
\[
  B_i=\bigl((a_i,\epsilon_i),(-a_i,\epsilon_i)\bigr),\qquad
  C_i=\bigl((-a_i,1-\epsilon_i),(a_i,1-\epsilon_i)\bigr).
\]
Concatenating these blocks with the two vertices whose first
coordinate is zero gives the sequence
\[
  P=B_1\cdots B_n\,
    \bigl((0,1-\epsilon_n),(0,\epsilon_n)\bigr)\,
    C_n\cdots C_1.
\]
For each $i$, the blocks $B_i$ and $C_i$ together contain all four
vertices with first coordinate $a_i$ or $-a_i$. Thus $P$ visits
every vertex exactly once and is a Hamilton path.

Since the $\epsilon_i$ alternate, every edge of $P$ outside the
blocks $B_i$ and $C_i$ joins the two copies of $\Z_v$. Within
each copy, the blocks give precisely the edges whose first
coordinates sum to zero. For a cross-edge
$\{(a,0),(b,1)\}$, define its \emph{cross-difference} to be $b-a$.
The edge immediately following $B_i$ joins $(-a_i,\epsilon_i)$
to $(a_i-1,1-\epsilon_i)$, even when $i=n$, and hence has
cross-difference $d_i=(-1)^{i-1}(2a_i-1).$
Swapping the two copies reverses $P$ and changes the sign of
each cross-difference. Thus the edge just before $C_i$ has
cross-difference $-d_i$. Including the central edge, we obtain
\[
  0,\ \pm1,\ \pm3,\ \ldots,\ \pm(2n-1).
\]
Each element of $\Z_v$ occurs exactly once in this list, since
the negatives of $1,3,\ldots,2n-1$ modulo $2n+1$ are
$2n,2n-2,\ldots,2$.

For $t\in\Z_v$, let $P_t$ be the image of $P$ under the translation
$\tau_t(a,\epsilon)=(a+t,\epsilon)$. An edge within either copy
belongs to $P_t$ if and only if its first coordinates sum to $2t$.
Since $v$ is odd, this determines $t$ uniquely. For a given
cross-edge, there is a unique edge of $P$ with the same
cross-difference. Matching their endpoints in $\Z_v\times\{0\}$
determines the unique translation taking one edge to the other.
Thus the paths $P_t$ partition $E(K_{2v})$.

For $g\in\Z_v$ and $d\in\Z_v\setminus\{0\}$, define
\begin{align*}
  F_g=&\{\{(g+x_i,0),(g+y_i,0)\}:1\le i\le n\}\\
       &\cup\{\{(g-x_i,1),(g-y_i,1)\}:1\le i\le n\}
       \cup\{\{(g,0),(g,1)\}\},\\
  D_d=&\{\{(a,0),(a+d,1)\}:a\in\Z_v\}.
\end{align*}
Since the pairs of $\mathcal S$ partition $\Z_v\setminus\{0\}$,
the first two families in $F_g$ cover every vertex exactly once
except $(g,0)$ and $(g,1)$, which form the last pair. Thus each
$F_g$ is a perfect matching, as is each $D_d$.

In each copy, the differences $\pm(x_i-y_i)$ of the
edges of $F_0$ exhaust $\Z_v\setminus\{0\}$ exactly once.
Given an edge in that copy, order its first coordinates as $a,b$.
Exactly one oriented edge of $F_0$ in the same copy has first
coordinates $x,y$ satisfying $y-x=b-a$. Thus the given edge
belongs to $F_g$ for exactly one $g$, namely $g=a-x=b-y$. A cross-edge
$\{(a,0),(b,1)\}$ belongs to $F_a$ if $a=b$ and to $D_{b-a}$
otherwise. Thus these $2v-1$ matchings also partition $E(K_{2v})$.

Fix $t\in\Z_v$. Since translation preserves cross-differences,
$P_t$ contains exactly one edge of each $D_d$. For $g\in\Z_v$,
the sums of the first coordinates of the edges in $F_g$ are
\[
  2g+s_i,\quad 2g-s_i\quad (1\le i\le n),\qquad 2g,
\]
where the last sum comes from the unique cross-edge of $F_g$.
By the skew condition, the values $\pm s_i$ exhaust
$\Z_v\setminus\{0\}$ exactly once. Thus the displayed sums
run through $\Z_v$ exactly once.
An edge of $F_g$ belongs to $P_t$ if and only if its first
coordinates sum to $2t$. We have already proved this for edges
within either copy. It also holds for the cross-edge
$\{(g,0),(g,1)\}$, since the only cross-edge of $P_t$ with
cross-difference zero is its central edge
$\{(t,0),(t,1)\}$, and $g=t$ if and only if $2g=2t$.
Consequently, $P_t$ and $F_g$ have exactly one edge in common.

Index the rows of a $v\times(2v-1)$ array by the paths and the
columns by the matchings. In each cell, place the unique edge
common to the corresponding path and matching.
Since both families partition $E(K_{2v})$, every pair of teams
occurs exactly once. Each row forms a Hamilton path and each
column is a perfect matching, as required.
\end{proof}

As a consequence of Theorem \ref{thm:main} and Lemma \ref{lem:H}, we obtain new infinite families of Hamilton path tournament designs.

\begin{theorem}
A Hamilton path tournament design exists on $n$ teams for $n\equiv2,10\pmod{12}$ and $n\ge14$.
\end{theorem}

\appendix
\section{Appendix: Five disjoint rotation orbits}\label{app:five-orbits}

We prove the choice of $w$ in Lemma~\ref{lem:five}. Fix
$K=\langle z\rangle=\{1,z,-1,-z\}$ and let $H$ be the subgroup
of order $\ell$ in $\Z_p^*$. Since $\ell\ge5$ is prime,
$H\cap K=\{1\}$. Every $w\in H\setminus\{1\}$ has order $\ell$,
and the five elements in
$$
b_1=1,\qquad
b_2=-\frac{1+w}{1-z},\qquad
b_3=\frac{1-w}{1-z},\qquad
b_4=-w,\qquad b_5=1-w
$$
are nonzero.
Two of these orbits coincide precisely when the ratio of their
representatives lies in $K$.

Set
$$
 S=\{2,\ 1\pm z,\ 2\pm z,\ -2\pm z,\ 1\pm2z\},\qquad
 C=S\cup S^{-1},
$$
where $S^{-1}=\{s^{-1}:s\in S\}$. These inverses exist since
$p>5$ and the products of the conjugate pairs are $2$ or $5$.
We claim that a coincidence of orbits implies $w\in C$.

Replacing $w$ by $w^{-1}$ and multiplying all five resulting
elements by $w$ gives
$$
  (-b_4,b_2,-b_3,-b_1,-b_5).
$$
Since $-1\in K$, this interchanges the first and fourth orbits
up to a common scaling. As $C$ is closed under inversion, it
suffices to check coincidences involving $b_1$ and those among
$b_2,b_3,b_5$.
The first and fourth orbits are distinct because $w\notin K$.
For $j=2,3,5$, respectively, the condition $b_j\in K$ yields
$$
 w\in -1+(1-z)K,\qquad
 w\in 1+(1-z)K,\qquad
 w\in 1+K.
$$
Since $(1-z)K=\{\pm1\pm z\}$, with independent signs, all values
outside $K\cup\{0\}$ in these three sets belong to $S$.

The orbits of $b_3$ and $b_5$ are distinct because
$(1-z)^4=-4\ne1$ in $\Z_p$. A coincidence between the orbits
of $b_2$ and $b_3$ would give $(1+w)/(1-w)\in K$. Equivalently,
$1+w=k(1-w)$ for $k\in K$. The choice $k=-1$ is impossible,
and $k=1,z,-z$ gives $w=0,z,-z$, respectively.

\begin{samepage}
Finally, if the orbits of $b_2$ and $b_5$ coincide, then
$$
 \frac{1+w}{1-w}=r\in(1-z)K,\qquad w=\frac{r-1}{r+1}.
$$
For $r=1\pm z$ this gives $(1\pm2z)/5=(1\mp2z)^{-1}$,
and for $r=-1\pm z$ it gives $1\pm2z$. This proves the claim.
\end{samepage}

Suppose that $H\setminus\{1\}\subseteq C$. Inversion permutes
$H$, so
$$\ell-1\le |C\cap H|\le |S\cap H|+|S^{-1}\cap H|=2|S\cap H|.$$
This bound allows overlaps between $S$ and $S^{-1}$.
The following four subsets of $S$ each lie in a single coset of $K$.
$$
  \{2\},\quad\{1+z,1-z\},\quad
  \{1+2z,2-z,-2+z\},\quad\{1-2z,2+z,-2-z\}.
$$
Indeed, $z(1-z)=1+z$, $-z(1+2z)=2-z$ and $z(1-2z)=2+z$.
Two elements of $H$ in the same coset have quotient in
$H\cap K=\{1\}$, so $|S\cap H|\le4$. By $\ell-1\le2|S\cap H|$,
the only possibilities are $\ell=5$ and $\ell=7$.

Suppose that $\ell\in\{5,7\}$.
An element $u\in S\cap H$ satisfies $u^\ell-1=0$ in $\Z_p$.
Expand $u^\ell-1$ as $a+bz$ using $z^2=-1$, with $a,b$ integers.
Multiplication by $a-bz$ gives
$0=(a+bz)(a-bz)=a^2+b^2$ in $\Z_p$, so $p\mid a^2+b^2$. The following expansions use the upper
sign for the first choice of $u$ in each row.
$$
\begin{array}{@{}lrrrr@{}}
\toprule
&\multicolumn{2}{c}{\ell=5}&\multicolumn{2}{c}{\ell=7}\\
\cmidrule(lr){2-3}\cmidrule(l){4-5}
 u & u^5-1 & a^2+b^2 & u^7-1 & a^2+b^2\\
\midrule
 2       &31&31^2&127&127^2\\
 1\pm z  &-5\mp4z&41&7\mp8z&113\\
 1\pm2z  &40\mp38z&3044&28\pm278z&78068\\
 2\pm z  &-39\pm41z&3202&-279\mp29z&78682\\
 -2\pm z &37\pm41z&3050&277\mp29z&77570\\
\bottomrule
\end{array}
$$
In each column headed $a^2+b^2$, the greatest common divisor of any
two entries is $1$ or $2$. Hence the odd prime $p$ can divide
an entry in at most one row for the given $\ell$. Furthermore,
if both choices in that row belonged to $H$, then
$a+bz=a-bz=0$ in $\Z_p$, forcing $p$ to divide both $a$ and $b$.
This is impossible, since $\gcd(a,b)$ is $1$ or $2$ in every
two-element row. Thus $|S\cap H|\le1$, contradicting $\ell-1\le2|S\cap H|$.

Choose $w\in H\setminus(C\cup\{1\})$. It has order $\ell$,
and the five rotation orbits $\mathcal O(b_1),\ldots,\mathcal O(b_5)$ are pairwise
disjoint, as required.


\begin{thebibliography}{99}
\small

\bibitem{A}
I.~Anderson, Combinatorial Designs and Tournaments, Oxford University Press, Oxford, 1997.

\bibitem{cgz}
K.~Chen, G.~Ge and L.~Zhu, Starters and related codes, J. Statist. Plann. Inference, 86 (2000), 379--395.

\bibitem{con}
R.L.~Constable, Positions in Room squares, in: Proceedings of the British Combinatorial Conference 1973,
London Math. Soc. Lecture Note Ser. 13, Cambridge University
Press, Cambridge, 1974, 23--26.

\bibitem{dd}
J.H.~Dinitz and M.H.~Dinitz, Enumeration of balanced tournament designs on $10$ points, J. Combin. Math. Combin. Comput., 52 (2005), 51--63.

\bibitem{ds}
J.H.~Dinitz and D.R.~Stinson, Room squares and related designs, in Contemporary Design Theory: A Collection of Surveys, John Wiley \& Sons, New York, 1992, 137--204.

\bibitem{gwf}
C.~Guo, X.~Wang, and T.~Feng, Cyclic balanced sampling plans excluding contiguous units with block size four, Discrete Math., 345 (2022), 112899.

\bibitem{H}
J.D.~Horton, Hamilton path tournament designs, Ars Combin., 27 (1989), 69--74.


\bibitem{it}
Y.T.~Ikebe and A.~Tamura, Construction of Hamilton path tournament designs, Graphs Combin., 27 (2011), 703--711.

\bibitem{lv}
E.R.~Lamken and S.A.~Vanstone, The existence of partitioned balanced tournament designs of side $4n+3$, Ann. Discrete Math., 34 (1987), 319--338.

\bibitem{Liaw}
Y.S.~Liaw, More $Z$-Cyclic Room Squares, Ars Combin., 52 (1999), 228--238.

\bibitem{lrs}
C.C.~Lindner, C.A.~Rodger, and D.R.~Stinson, Nesting of cycle systems of odd length, Discrete Math., 77 (1989), 191--203.


\bibitem{ls}
S.~Lins and P.J.~Schellenberg, The existence of skew strong starters in $\Z_{16t^2+1}$: a simpler proof, Ars Combin., 11 (1981), 123--129.

\bibitem{mn}
R.C.~Mullin and E.~Nemeth, An existence theorem for Room squares, Canad. Math. Bull., 12 (1969), 493--497.

\bibitem{pc}
R.~Pan and Y.~Chang, Combinatorial constructions for maximum optical orthogonal signature pattern codes, Discrete Math., 313 (2013), 2918--2931.

\bibitem{sm}
R.G.~Stanton and R.C.~Mullin, Construction of Room squares, Ann. Math. Statist., 39 (1968), 1540--1548.

\bibitem{s1981}
D.R.~Stinson, The spectrum of skew Room squares, J. Austral. Math. Soc. A, 31 (1981), 475--480.


\bibitem{st}
D.R.~Stinson, Some new results on skew frame starters in cyclic groups, Discrete Math., 346 (2023), 113476.

\bibitem{sw}
D.R.~Stinson and W.D.~Wallis, Some designs used in constructing skew Room squares, Ann. Discrete Math., 8 (1980), 171--175.

\bibitem{wm}
W.D.~Wallis and R.C.~Mullin, Recent advances in complementary and skew Room squares, Congr. Numer., 8 (1973), 521--532.

\bibitem{wf}
D.~Wu and P.~Fan, Constructions of optimal quaternary constant weight codes via group divisible designs, Discrete Math., 309 (2009), 6009--6013.


\bibitem{zg}
M.~Zhu and G.~Ge,  $4\text{-}^*GDD(6^n)$s and related optimal quaternary constant-weight codes, J. Combin. Des. 20 (2012), 509--526.
\end{thebibliography}
\end{document}